\pdfoutput=1
\documentclass[preprint,12pt,nopreprintline]{elsarticle}

\usepackage{amsmath,amssymb,amsfonts,amsthm}
\usepackage{mathtools}
\usepackage{graphicx}
\usepackage{booktabs}
\usepackage{array}
\usepackage[hidelinks]{hyperref}
\usepackage[capitalise,noabbrev]{cleveref}
\usepackage{xcolor}
\usepackage{xurl}
\usepackage{placeins}
\newtheorem{prop}{Proposition}
\newtheorem{lem}{Lemma}

\newtheorem{assumption}{Assumption}
\theoremstyle{remark}

\newcommand{\Ltwo}{L^2}
\newcommand{\GM}[1]{\mathrm{GM}(#1)}
\newcommand{\Chol}[1]{\mathrm{Chol}(#1)}
\newcommand{\LT}[1]{\mathrm{LT}(#1)}
\newcommand{\vecl}{\operatorname{vecl}}

\newcommand{\tr}{\operatorname{tr}}
\newcommand{\diag}{\operatorname{diag}}
\newcommand{\Ex}[1]{\mathbb{E}_{#1}}
\newcommand{\SW}{\mathrm{SW}_1}
\newcommand{\lfloorm}[1]{\lfloor #1 \rfloor}
\newcommand{\DD}{\mathbb{D}}
\newcommand{\logt}{\widetilde{\log}}
\newcommand{\expt}{\widetilde{\exp}}
\newcommand{\Rbb}{\mathbb{R}}
\newcommand{\Simplex}[1]{\Delta_{#1}}
\newcommand{\grad}{\operatorname{grad}}
\newcommand{\Div}{\operatorname{div}}
\newcommand{\Hess}{\operatorname{Hess}}

\journal{European Journal of Control}

\begin{document}

\begin{frontmatter}

\title{Projection Filtering on Gaussian-Mixture Manifolds:\\
Closed-Form Direct-$\Ltwo$ Geometry in the Log-Cholesky Chart}
\author[kfupm]{Muhammad F. Emzir}
\ead{muhammad.emzir@kfupm.edu.sa}
\address[kfupm]{Control and Instrumentation Engineering Department and IRC for
Smart Mobility and Logistics, King Fahd University of Petroleum and Minerals,
Dhahran 31261, Saudi Arabia}

\begin{abstract}
In this paper, we propose a projection filter on the manifold of Gaussian mixtures where, in addition to the weights, the means and covariances of the components are also treated as free parameters. To obtain the projection filter ODE, we use the direct $\Ltwo$ metric of Armstrong and Brigo (2016). This allows the projected Fokker--Planck equation to be reduced to evaluations of Gaussian expectations of certain functions, which are exact for the class of SDEs with polynomial drift and diffusion. Unlike many Gaussian-sum filter methods which either lack component weight updates or address the weight update via an optimization procedure, the direct $\Ltwo$ projection gives a locally optimal joint propagation of weights, means, and covariances. We show how to implement the projected Fokker--Planck ODE by parametrizing each component as one Cholesky matrix, following Hosseini and Sra (2015), and then writing the projected Fokker--Planck equations using the log-Cholesky chart of Lin (2019). We then evaluate the effectiveness of the proposed approach on the stochastic Lorenz system and on atmospheric re-entry dynamics, where we compare the Fokker--Planck projection against existing Gaussian-mixture methods, including the adaptive splitting and combining ones. We then complete the numerical evaluation by applying the projection method to the continuous-discrete filtering problem of the re-entry dynamics, where, with a fixed number of eight components, it attains the smallest median sliced Wasserstein distance and cross-entropy at every update among the compared Gaussian-mixture filters, at a higher computational cost.

\end{abstract}


\end{frontmatter}

\section{Introduction}
\label{sec:intro}

The density of an It\^{o} process evolves by the Fokker--Planck equation. In the continuous-discrete filtering case, a nonlinear filter must provide an approximation of the solution of the Fokker--Planck equation between observations. The Gaussian-based continuous-discrete filtering methods \cite{ito2000,sarkka2007} keep a single Gaussian while the Gaussian-sum filters \cite{sorenson1971,alspach1972} keep a mixture whose components are propagated independently, but with the weights frozen during prediction and updated only at measurements by Bayes' rule. The weights are re-fitted in \cite{terejanu2011} through a Fokker--Planck residual on the simplex, with the components still propagated separately. Adaptive splitting (see \cite{demars2011,demars2013,zanetti2025,schneiderheinze2026,kim2026} and the references therein) splits the mixture where the propagation of a component becomes nonlinear, each resulting component being propagated independently. Some of these methods \cite{schneiderheinze2026,kim2026} then apply a merging algorithm based on the bound of \cite{runnalls2007} to limit the number of components. The particle--Gaussian-mixture filters \cite{raihan2018} adapt the whole mixture, but through Monte Carlo transport and a re-fitting heuristic.

A completely different approach is taken by the projection filter \cite{hanzon1991,brigo1998,brigo1999}. The projection filter provides a geometric foundation to optimally approximate the Fokker--Planck equations. In the projection filter, the time derivative of the density (or the square root of the density) is approximated by its orthogonal projection onto the tangent space of a finite-dimensional manifold related to a certain class of parametric densities. In the case that the manifold consists of the square roots of a class of parametric densities, it induces the Fisher--Rao metric \cite{amari2000}. When the class of parametric densities is chosen as the Gaussian-mixture manifold, the Fisher--Rao metric components cannot be calculated in closed form. 
However, when we assume that the densities induced by the It\^{o} process belong to $\Ltwo$, a new metric known as the \emph{direct} $\Ltwo$ metric can be used \cite{armstrong2016}. Unlike the Fisher--Rao metric, this metric can be computed in closed form, as we will show here; see also \cite{brigo2013,armstrong2016}. A full continuous-continuous projection filter method was developed in \cite{armstrong2016} using this metric for the univariate Gaussian mixture family. If the drift, diffusion, and measurement functions are finite sums of polynomials times exponentials of quadratic functions, the integrals in the projection filter can be evaluated analytically.

Most of the works on the projection filter \cite{hanzon1991,brigo1998,brigo1999,emzir2023,emzir2024,emzir2025cd} are developed on the exponential family manifold under the Fisher--Rao metric. In this setting, the projection filter must keep the natural parameter in its admissible set, which numerical integration does not guarantee. Recent approaches aim to keep the natural parameters in their admissible set \cite{emzir2026sip,emzir2026sos}. However, they are either computationally costly or do not achieve this fully. In addition, in the exponential-family setting, the Fisher--Rao metric itself requires quadrature at every step. A Gaussian-mixture projection filter under the $\Ltwo$ metric avoids these issues. The positivity of the density and its normalization are enforced by construction; under the direct $\Ltwo$ metric, the metric can be computed in closed form; and, unlike in most Gaussian-mixture based filtering methods, the weights evolve during prediction jointly with the means and covariances as one deterministic ODE. The main drawback of using the direct $\Ltwo$ metric is that, unlike the Fisher--Rao metric, which is invariant to nonlinear transformations of the state, the direct $\Ltwo$ metric is invariant, up to a constant factor, only to affine ones.

In this paper, we make the following contributions.
\begin{enumerate}
\item We develop the projection filter on the manifold $\GM{n}$ of multivariate Gaussian mixtures with $K$ components, with weights, means and covariances all free, which extends the univariate mixtures of \cite{armstrong2016}. We combine the augmented symmetric positive definite packing of \cite{hosseini2015} with the log-Cholesky chart of \cite{lin2019}. This yields projected Fokker--Planck dynamics that do not need a specialized ODE solver and can be solved using standard ODE solvers (e.g., explicit Runge--Kutta schemes).
\item We show that in the direct $\Ltwo$ metric every matrix entry of the $\GM{n}$ metric is a mixed second derivative of a scalar quantity. Every component is obtained in closed form (\cref{prop:blocks}), extending the univariate case of \cite{armstrong2016}, so the metric needs no quadrature evaluation.
\item We show that the projected Fokker--Planck right-hand side is a sum of Gaussian expectations of the SDE drift and the quadratic factor of the diffusion against the product Gaussians of each pair (\cref{prop:rhs}). These expectations can be evaluated exactly for polynomial drift and diffusion, as in the univariate case of \cite{armstrong2016}.
\item We evaluate the effectiveness of the proposed approach on the stochastic Lorenz system and on the atmospheric re-entry benchmark against particle references and the adaptive Gaussian-mixture methods of \cite{zanetti2025,schneiderheinze2026,kim2026}, and, on the re-entry benchmark, also against extended Kalman and sigma-point Gaussian-sum prediction.
\end{enumerate}

 \subsection{Notation} \label{sec:notation}

Given a square matrix $A$, we denote $\lfloorm{A}$ as its strictly lower triangular part and $\DD(A)$ as its diagonal part. For two given matrices $A,B$ of the same dimension, the Frobenius inner product is denoted as $(A \mid B) \coloneqq \tr(A^{\top} B)$. 
We denote $\LT{r}$ as the set of lower triangular $r \times r$ matrices, and $\Chol{r} \subset \LT{r}$ is the subset of those with positive diagonal. Further, we denote $\vecl(A) \in \Rbb^{r(r+1)/2}$ as the vector of the lower-triangular entries of $A \in \LT{r}$, and we write $I_r$ for the $r \times r$ identity matrix. 
For $f, g \in \Ltwo(\Rbb^d)$, $\langle f, g \rangle \coloneqq \int_{\Rbb^d} f g \, dx$. We denote $\Ex{q}[\cdot]$ as the expectation under $q$ and  
$\mathcal{N}(x; \mu, \Sigma)$ the Gaussian density. Differential-geometric notation follows \cite{tu2008}; $T_p M$ is the tangent space of a manifold $M$ at
$p$ and, for a smooth map $F$ between manifolds, $F_{\ast,p}$ denotes its differential at $p$. Following the same reference, $\grad\phi$ is the gradient of a function $\phi$ on $\Rbb^d$ and $\Div X$ the divergence of a vector field $X$ on $\Rbb^d$, which for a matrix-valued $X$ is taken column by column. We also write $\Hess\phi$ for the Hessian of $\phi$. In what follows, $d$ is the state
dimension, $K = n+1$ the number of components in a Gaussian mixture, $m \coloneqq (d+1)(d+2)/2$ the number of parameters (weight, mean and precision factor) per component and $N \coloneqq K m$. We denote $\Simplex{n}$ as the open simplex in $\Rbb^{K}$. \section{Gaussian-mixture manifold and chart}
\label{sec:manifold}
To establish the main results, in this section we begin with some definitions and assumptions. 
The Gaussian-mixture manifold with $K$ components is
\begin{equation}\label{eq:gm}
\begin{aligned}
  \GM{n} \coloneqq &\left\{ \sum_{i=1}^{K} \lambda_i q_i(x; \mu_i, L_i)
  : \lambda \in \Simplex{n}, \mu_i \in \Rbb^d,\, L_i \in \Chol{d} \right\},
\end{aligned}
\end{equation}
where $q_i(x; \mu_i, L_i) \coloneqq \mathcal{N}(x; \mu_i, (L_iL_i^\top)^{-1})$, with precision $\Omega_i \coloneqq L_iL_i^\top$ and covariance $\Sigma_i \coloneqq \Omega_i^{-1}$. 

\begin{assumption}\label{asm:regular}
The component pairs $(\mu_i, \Sigma_i)$, $i = 1, \dots, K$, are pairwise distinct. 
\end{assumption}

Under \Cref{asm:regular}, $\{q_i, \partial_{\mu_i} q_i, \partial_{L_i}q_i\}_{i=1}^{K}$ are linearly independent in $\Ltwo(\Rbb^d)$, which implies that the corresponding metrics (see \cref{sec:metric}) are invertible.
Further, under this assumption the constraint $\sum_{i=1}^{K} \lambda_i = 1$ on the positive weights defines a regular level set of dimension $N-1$ in the $N$-dimensional parameter space, and the map from the parameters to the density has an injective differential there, so \eqref{eq:gm} is an immersed submanifold of $\Ltwo(\Rbb^d)$ of dimension $N-1$ \cite[Sections 9 and 11]{tu2008}. 

Following \cite{hosseini2015}, we gather each component and its weight into a Cholesky matrix,
\begin{equation}\label{eq:s_representation}
  S_i \coloneqq \begin{bmatrix} \lambda_i & 0^\top \\ \mu_i & L_i \end{bmatrix}
  \in \Chol{d+1},
\end{equation}
which turns the triplet $(\lambda_i, \mu_i, L_i)$ into $S_i \in \Chol{d+1}$, on which we use the following log-Cholesky chart of \cite{lin2019},
\begin{equation}\label{eq:logchol}
\begin{aligned}
  \logt &: \Chol{r} \to \LT{r}, &\quad \logt(S_i) &\coloneqq \lfloorm{S_i} + \log \DD(S_i), \\
  \expt &\coloneqq \logt^{-1}, &\quad \expt(X) &= \lfloorm{X} + \exp \DD(X),
\end{aligned}
\end{equation}
with $\log, \exp$ entrywise on the diagonal. The map $\logt$ is a diffeomorphism from $\Chol{r}$ onto $\LT{r}$. In this setting, for $S = (S_1, \dots, S_K) \in \Chol{d+1}^K$ we define $\hat{p}_S \coloneqq \sum_{i=1}^{K} (S_i)_{11}\, q_i(\cdot\,; \mu_i, L_i)$, with $\mu_i$ and $L_i$ the blocks of $S_i$ in \eqref{eq:s_representation}, which gives the map $\hat{p} : S \mapsto \hat{p}_S$; then $\hat{p}_S \in \GM{n}$ exactly when $\sum_{i=1}^{K} (S_i)_{11} = 1$.
The benefit of the chart \eqref{eq:logchol} is that it maps $S_i \in \Chol{d+1}$ onto $\LT{d+1}$, which is an affine space. 
Using \eqref{eq:logchol}, we set 
\begin{equation}\label{eq:coords}
  s_i \coloneqq \vecl(\logt(S_i)), w_i \coloneqq \log \lambda_i,
  \nu_i \coloneqq \vecl(\logt(L_i)).
\end{equation}
Notice that each $s_i$ can be identified with the triplet $(w_i, \mu_i, \nu_i)$ by rearranging the order of its entries. Therefore, any $\hat{p}_S \in \GM{n}$ can be identified by its vector parameter $\theta = (s_1, \dots, s_{K}) \in \Rbb^N$. 
By defining $p_\theta \coloneqq \hat{p}_{S(\theta)}$ where $S(\theta) = \widetilde{\exp}(\vecl^{-1}(\theta))$, where we use the shorthand $ \widetilde{\exp}(\vecl^{-1}(\theta)) \coloneqq (\widetilde{\exp}(\vecl^{-1}(s_1)),\ldots,\widetilde{\exp}(\vecl^{-1}(s_{K})))$, the map $p : \theta \mapsto p_\theta$ is defined on all of $\Rbb^N$ with the constraint being $\sum_{i=1}^{K}\exp(w_i)=1$.

\begin{lem}\label{lem:ambient-diff}
Let $W = (W_1, \dots, W_{K}) \in \LT{d+1}^{K}$ be a direction with $W_1,\dots,W_{K}$ all zero except the $i$-th,
\begin{equation}\label{eq:direction}
  W_i = \begin{bmatrix} \alpha & 0^\top \\ u & U \end{bmatrix} \in \LT{d+1},
  \quad \alpha \in \Rbb, \quad u \in \Rbb^d, \quad U \in \LT{d}.
\end{equation}
Then, with $r_i \coloneqq x - \mu_i$, the differential of $S \mapsto \hat{p}_S$ at $S$
along $W$ is the $\Ltwo(\Rbb^d)$ function
\begin{equation}\label{eq:ambient-diff}
  \hat{p}_{\ast,S}(W) = ( G_i \mid W_i ), \quad
  G_i \coloneqq q_i \begin{bmatrix} 1 & 0^\top \\
  \lambda_i \Omega_i r_i & \lambda_i (L_i^{-\top} - r_i r_i^\top L_i)
  \end{bmatrix},
\end{equation}
where $( G_i \mid W_i )$ involves only the lower triangle of $G_i$, so that the upper
triangular $L_i^{-\top}$ enters through its diagonal only.
\end{lem}

\begin{proof}
Fix $W$ as in \eqref{eq:direction}. Notice there is an $\epsilon > 0$ with $S + t W \in \Chol{d+1}^{K}$ for every $t\in (-\epsilon,\epsilon)$, on which $\lambda(t) \coloneqq \lambda_i + t \alpha$ is positive and $L(t) \coloneqq L_i + t U$ is lower triangular with positive diagonal. Write also $\mu(t) \coloneqq \mu_i + t u$, $r(t) \coloneqq x - \mu(t)$ and $\varphi_t \coloneqq \lambda(t) \, q(\cdot \,; \mu(t), L(t))$, where $q(x; \mu, L) \coloneqq \mathcal{N}(x; \mu, L^{-\top}L^{-1})$. Components enter \eqref{eq:gm} additively and $W$ moves the $i$-th component alone, so the other $K-1$ summands of $\hat{p}_{S + tW}$ and of $\hat{p}_S$ agree and cancel from the difference quotient, leaving
\begin{equation}\label{eq:diffquot}
  \hat{p}_{\ast,S}(W) = \lim_{t \to 0} \frac{\hat{p}_{S + tW} - \hat{p}_S}{t}   = \dot\varphi_0 .
\end{equation}
Notice
\begin{equation}\label{eq:logq}
  \log q(x; \mu(t), L(t)) = \log \det L(t)
  - \tfrac{1}{2} r(t)^\top L(t) L(t)^\top r(t) - \tfrac{d}{2} \log 2 \pi ,
\end{equation}
which is smooth in $t$ on $(-\epsilon,\epsilon)$. Differentiating its first term at $t = 0$ gives $\sum_j U_{jj} / (L_i)_{jj} = \tr(L_i^{-1} U) = ( L_i^{-\top} \mid U )$. For the quadratic term, the product rule with $\dot{r}(0) = -u$ and $\dot{L}(0) = U$ gives
\begin{equation*}
\begin{aligned}
  \frac{d}{dt} \Big|_{t = 0} r(t)^\top L(t) L(t)^\top r(t)
  &= -2 u^\top \Omega_i r_i + r_i^\top (U L_i^\top + L_i U^\top) r_i \\
  &= -2 u^\top \Omega_i r_i + 2 r_i^\top U L_i^\top r_i.
\end{aligned}
\end{equation*}
Collecting the two terms of \eqref{eq:logq},
\begin{equation}\label{eq:dlogq}
  \frac{d}{dt} \Big|_{t = 0} \log q(x; \mu(t), L(t))
  = (\Omega_i r_i)^\top u + ( L_i^{-\top} - r_i r_i^\top L_i \mid U ),
\end{equation}
and since $q$ is positive the chain rule turns \eqref{eq:dlogq} into the derivative of $q$ itself on multiplication by $q_i$. The product rule in
$\varphi_t$, with $\dot\lambda(0) = \alpha$, then gives
\begin{equation}\label{eq:phidot}
  \dot\varphi_0 = q_i \Bigl[ \alpha + \lambda_i (\Omega_i r_i)^\top u
  + \lambda_i \bigl( L_i^{-\top} - r_i r_i^\top L_i \mid U \bigr) \Bigr],
\end{equation}
which yields \eqref{eq:ambient-diff}.
\end{proof}

\begin{lem}\label{lem:phi-adjoint}
For a given $L_i \in \Chol{d}$, let
\begin{equation}\label{eq:phi-def}
  \Phi_i : \Rbb^{d \times d} \to \LT{d}, \quad
  \Phi_i(Y) \coloneqq \lfloorm{Y} + \DD(L_i) \DD(Y) .
\end{equation}
Then for any square $A$ and any $V \in \LT{d}$,
\begin{equation}\label{eq:phi-adjoint}
  ( A \mid \Phi_i(V) ) = ( \Phi_i(A) \mid V ) ,
\end{equation}
so that $\Phi_i$ is self-adjoint for $( \cdot \mid \cdot )$. Further, for any
$A, B \in \LT{d}$,
\begin{equation}\label{eq:vecl-pairing}
  ( A \mid B ) = \vecl(A)^\top \vecl(B) .
\end{equation}
\end{lem}
\begin{proof}
Since $\Phi_i(V) \in \LT{d}$, we have 
$
  ( A \mid \Phi_i(V) ) = \sum_{j,k} A_{jk} [\Phi_i(V)]_{jk} = \sum_{j > k} A_{jk} V_{jk}
  + \sum_j (L_i)_{jj} A_{jj} V_{jj}.
$
Further, 
$
  ( \Phi_i(A) \mid V ) = \sum_{j,k}  [\Phi_i(A)]_{jk} V_{jk} = \sum_{j > k} A_{jk} V_{jk}
  + \sum_j (L_i)_{jj} A_{jj} V_{jj},
$
which implies \eqref{eq:phi-adjoint}. For
\eqref{eq:vecl-pairing}, when both matrices are lower triangular the pairing
reduces to $( A \mid B ) = \sum_{j \ge k} A_{jk} B_{jk} = \vecl(A)^\top \vecl(B)$.
\end{proof}

\begin{prop}\label{prop:chart-gen}
For given $\theta \in \mathbb{R}^N$ and $\delta s = (\delta s_1, \dots, \delta s_{K}) \in \mathbb{R}^N$, whose $i$-th increment is written in the triplet order $\delta s_i = (\delta w_i,\delta \mu_i, \delta \nu_i)$ of \eqref{eq:coords},
\begin{equation}\label{eq:chart-gen}
  p_{\ast,\theta} (\delta s) = \sum_{i=1}^{K} \bigl( (\partial_{w_i} p_\theta) \delta w_i + (\partial_{\mu_i} p_\theta) ^\top \delta \mu _i + (\partial_{\nu_i} p_\theta)^\top \delta \nu_i \bigr)
\end{equation}
where
\begin{subequations}\label{eq:chart-generators}
\begin{align}
  \partial_{w_i} p_\theta =& \lambda_i q_i ,\label{eq:dp_dw}\\
  \partial_{\mu_i} p_\theta =& \lambda_i q_i \Omega_i r_i \label{eq:dp_dmu},\\
  \partial_{\nu_i} p_\theta =& \lambda_i q_i \vecl(M_i) \label{eq:dp_dnu},
\end{align}  
\end{subequations}
where $\Phi_i$ is defined in \cref{lem:phi-adjoint} and $M_i \coloneqq I_d - \Phi_i(r_i r_i^\top L_i)$.
\end{prop}
\begin{proof}
We first place the coordinates \eqref{eq:coords} in the chart matrix. Using \eqref{eq:s_representation}, $\DD(S_i) = \diag(\lambda_i, \DD(L_i))$ and $\lfloorm{S_i}$ carries $\mu_i$ in its first column and $\lfloorm{L_i}$ in its trailing block, so \eqref{eq:logchol} gives
\begin{equation}\label{eq:chart-matrix}
  \logt(S_i) = \begin{bmatrix} w_i & 0^\top \\ \mu_i & \ell_i \end{bmatrix},
  \quad \ell_i \coloneqq \logt(L_i),
\end{equation}
where $\vecl(\ell_i) = \nu_i$. The increment $\delta s_i$ is identified with the chart direction
\begin{equation}\label{eq:chart-direction}
  \delta X_i = \begin{bmatrix} \delta w_i & 0^\top \\ \delta \mu_i & \delta \ell_i \end{bmatrix} \in \LT{d+1},
  \quad \vecl(\delta \ell_i) = \delta \nu_i .
\end{equation}
Using \eqref{eq:logchol}
\begin{equation}
\begin{aligned}\label{eq:expt-push}
  \widetilde{\exp}_{\ast,\widetilde{\log}(S_i)}(\delta X_i) =& \lfloorm{\delta X_i} + \DD(S_i) \DD(\delta X_i),\\
=& \begin{bmatrix} \lambda_i \delta w_i & 0^\top \\ \delta \mu_i & \lfloorm{\delta \ell_i}+  \DD(L_i) \DD(\delta \ell_i)\end{bmatrix}.
\end{aligned}  
\end{equation}
Let $\widetilde{\log}(S)\coloneqq (\widetilde{\log}(S_1),\ldots,\widetilde{\log}(S_{K}))$. By the chain rule, using \eqref{eq:ambient-diff}, \eqref{eq:expt-push} and $\vecl^{-1}_{\ast,s_i}(\delta s_i) = \vecl^{-1}(\delta s_i)$, we obtain

\begin{align*}
  p_{\ast,\theta} (\delta s) =& \hat{p}_{\ast,S} \circ \widetilde{\exp}_{\ast,\widetilde{\log}(S)} \circ \vecl^{-1}_{\ast,\theta} (\delta s)\\
  =& \sum_{i=1}^{K} ( G_i \mid \widetilde{\exp}_{\ast,\widetilde{\log}(S_i)}(\delta X_i) )\\
  =& \sum_{i=1}^{K} \lambda_i q_i (\delta w_i +  r_i^\top \Omega_i \delta \mu_i) \\
  &+ \sum_{i=1}^{K} \lambda_i q_i(L_i^{-\top} - r_i r_i^\top  L_i \mid \lfloorm{\delta \ell_i}+  \DD(L_i) \DD(\delta \ell_i)) 
\end{align*}
From the last equality, we can identify \eqref{eq:dp_dw} and \eqref{eq:dp_dmu}. For \eqref{eq:dp_dnu}, the Frobenius inner product in the last term of the last equality equals $( L_i^{-\top} - r_i r_i^\top L_i \mid \Phi_i(\delta \ell_i) )$. Applying \eqref{eq:phi-adjoint} of \cref{lem:phi-adjoint} with $A = L_i^{-\top} - r_i r_i^\top L_i$ and $V = \delta \ell_i$, where $L_i^{-\top}$ is upper triangular with $\lfloorm{L_i^{-\top}} = 0$ and $\DD(L_i) \DD(L_i^{-\top}) = I_d$, yields
\begin{equation}\label{eq:phi-of-G}
  \Phi_i \bigl( L_i^{-\top} - r_i r_i^\top L_i \bigr) = I_d - \lfloorm{r_i r_i^\top L_i} - \DD(L_i) \DD(r_i r_i^\top L_i) = M_i .
\end{equation}
Both $M_i$ and $\delta \ell_i$ are lower triangular, so \eqref{eq:vecl-pairing} gives $( M_i \mid \delta \ell_i ) = \vecl(M_i)^\top \vecl(\delta \ell_i) = \vecl(M_i)^\top \delta \nu_i$, which yields \eqref{eq:dp_dnu}. 
\end{proof}

Observe that there are $N$ ambient tangent vectors, functions of $x$, that span one dimension more than $T_{p_\theta} \GM{n}$ has, which we address in \Cref{sec:constraint}. In what follows, we identify elements of $\GM{n}$ directly by $\theta$; i.e., $p_\theta \in \GM{n}$. \section{The direct $\Ltwo$ metric}\label{sec:metric}
\subsection{Explicit form}\label{sec:explicit_form_metric}
We follow \cite{brigo2013,armstrong2016} by using the direct $\Ltwo$ metric on $\GM{n}$. For coordinates $k, l \in \{w_i, \mu_i, \nu_i\}_{i=1}^{K}$ of $\theta$, the metric component is $g_{kl} = \langle \partial_k p_\theta, \partial_l p_\theta \rangle$. In what follows, we show that the metric components are related to the Hessian of a Gaussian probability distribution, and can be written in closed form.
\begin{lem}\label{lem:hessian}
For components $i, j$, including $i = j$, with $s_i,s_j \in \mathbb{R}^m$, $s_i = (w_i, \mu_i, \nu_i)$
\begin{subequations}
\begin{align}
g_{ij} &= \frac{\partial^2 \big[ \lambda_i \tilde{\lambda}_j \,
\beta_{ij} \big]}
{\partial s_i \, \partial \tilde{s}_j} \Big|_{\tilde{s} = s},
\label{eq:metric-reduce} \\
\beta_{ij} &\coloneqq \int_{\Rbb^d} q_i q_j \, dx
= \mathcal{N}(\mu_i; \mu_j, \Sigma_i + \Sigma_j),
\label{eq:beta}
\end{align}  
\end{subequations}
where $\tilde{s}_j$ is differentiated independently, then identified with $s_j$.
\end{lem}

\begin{proof}
The parametric density $p_\theta \in \GM{n}$ depends on $s_i$ only through $\lambda_i q_i$, hence $\partial p_\theta / \partial s_i = \partial (\lambda_i q_i) / \partial s_i$. Therefore, the $(i,j)$-th block of the metric is given by
\begin{equation}
\begin{aligned}
g_{ij} &= \int_{\Rbb^d} \frac{\partial (\lambda_i q_i)}{\partial s_i} \,
\frac{\partial (\tilde{\lambda}_j \tilde{q}_j)}{\partial \tilde{s}_j^\top} \, dx \, \Big|_{\tilde{s} = s} \\
&= \frac{\partial^2}{\partial s_i \, \partial \tilde{s}_j} \int_{\Rbb^d}
\lambda_i \tilde{\lambda}_j \, q_i \tilde{q}_j \, dx \, \Big|_{\tilde{s} = s} ,
\end{aligned}  
\end{equation}
the exchange of integral and derivatives being permitted by dominated convergence. After some calculations, we obtain the inner integral as $\lambda_i \tilde{\lambda}_j \beta_{ij}$ by the
definition of $\beta_{ij}$ in \eqref{eq:beta}, which leads to \eqref{eq:metric-reduce}.
\end{proof}
\Cref{lem:hessian} shows that each $(i,j)$ block can be obtained by differentiating $\beta_{ij}$. Next, we will obtain the closed form of $g_{ij}$. For this, let us write $\Xi_{ij} \coloneqq \Sigma_i + \Sigma_j$, $\tilde{\mu}_{ij} \coloneqq
\mu_i - \mu_j$, $v_{ij} \coloneqq \Xi_{ij}^{-1} \tilde{\mu}_{ij}$, $B_{ij} \coloneqq \Xi_{ij}^{-1} - v_{ij} v_{ij}^\top$ and $\ell_i \coloneqq
\logt(L_i)$, so that $\nu_i = \vecl(\ell_i)$. We first establish the following lemma.

\begin{lem}\label{lem:dbeta}
For given components $i, j$, including $i = j$, the partial derivatives of
$\beta_{ij}$ with respect to $\mu_i$, $\mu_j$ and $\ell_i$ satisfy
\begin{subequations}\label{eq:dbeta}
\begin{align}
  \partial_{\mu_i} \beta_{ij} =& -\beta_{ij} v_{ij} \label{eq:dbeta_mu} ,\\
  \partial_{\mu_i} \partial_{\mu_j}^\top \beta_{ij} =& \beta_{ij} B_{ij} \label{eq:dbeta_mumu} ,\\
  \partial_{\ell_i} \beta_{ij} =& \beta_{ij} \Phi_i(P_{ij} L_i) \label{eq:dbeta_ell} ,
\end{align}
\end{subequations}
in which $P_{ij} \coloneqq \Sigma_i B_{ij} \Sigma_i$ and $\Phi_i$ is that of \cref{lem:phi-adjoint}. Further, $\partial_{\nu_i} \beta_{ij} = \beta_{ij} \vecl(\Phi_i(P_{ij} L_i))$. The same identities hold with $i$ and $j$ exchanged,
the sign of $v_{ij}$ reversing.
\end{lem}

\begin{proof}
Using \eqref{eq:beta},
\begin{equation}\label{eq:logbeta}
  \log \beta_{ij} = -\tfrac{d}{2}\log(2\pi) - \tfrac{1}{2} \log \det \Xi_{ij}
  - \tfrac{1}{2} \tilde{\mu}_{ij}^\top \Xi_{ij}^{-1} \tilde{\mu}_{ij} .
\end{equation}
The means $\{\mu_i\}$ enter \eqref{eq:logbeta} only
through $\tilde{\mu}_{ij}$, with $\partial_{\mu_i} \tilde{\mu}_{ij} = I_d = -
\partial_{\mu_j} \tilde{\mu}_{ij}$, so
\begin{equation}\label{eq:dlogbeta-mu}
  \partial_{\mu_i} \log \beta_{ij} = -\Xi_{ij}^{-1} \tilde{\mu}_{ij}
  = -v_{ij} , \quad
  \partial_{\mu_j} \log \beta_{ij} = v_{ij} .
\end{equation}
From the first equality, we can identify \eqref{eq:dbeta_mu}. Differentiating
its $j$ counterpart $\partial_{\mu_j} \beta_{ij} = \beta_{ij} v_{ij}^\top$
once more in $\mu_i$, at fixed $\Xi_{ij}$ and with $\partial_{\mu_i}
v_{ij}^\top = \Xi_{ij}^{-1}$, the product rule gives
\begin{equation*}
\begin{aligned}
\partial_{\mu_i} \partial_{\mu_j}^\top \beta_{ij}
=& \big( \partial_{\mu_i} \beta_{ij} \big) v_{ij}^\top
+ \beta_{ij} \, \partial_{\mu_i} v_{ij}^\top \\
=& \beta_{ij} \big( \Xi_{ij}^{-1} - v_{ij} v_{ij}^\top \big)
= \beta_{ij} B_{ij} ,
\end{aligned}
\end{equation*}
which is \eqref{eq:dbeta_mumu}.

For \eqref{eq:dbeta_ell}, consider $\beta_{ij}$ as a function of $\Sigma_i$ at fixed $(\mu_i, \mu_j, \Sigma_j)$. 
For a fixed symmetric increment $\delta \Sigma_i$, let $\Xi(t) \coloneqq \Xi_{ij} + t \, \delta \Sigma_i$. Since
$\det \Xi(t) = \det \Xi_{ij} \det ( I_d + t \, \Xi_{ij}^{-1} \delta \Sigma_i )$,
where $\det(I_d + t A) = 1 + t \tr A + O(t^2)$ and $\log(1+u)/u \to 1$,
\begin{equation}\label{eq:dlogdet}
  \lim_{t \to 0} \tfrac{1}{t} \big[ \log \det \Xi(t) - \log \det \Xi_{ij}
  \big] = ( \Xi_{ij}^{-1} \mid \delta \Sigma_i ) .
\end{equation}
From the identity $\Xi(t)^{-1} = \Xi_{ij}^{-1} - t \, \Xi(t)^{-1} \delta \Sigma_i \, \Xi_{ij}^{-1}$ we obtain
\begin{equation}\label{eq:dinvquad}
  \lim_{t \to 0} \tfrac{1}{t} \big[ \tilde{\mu}_{ij}^\top \big( \Xi(t)^{-1}
  - \Xi_{ij}^{-1} \big) \tilde{\mu}_{ij} \big]
  = - ( v_{ij} v_{ij}^\top \mid \delta \Sigma_i ) ,
\end{equation}
using $v_{ij}^\top \delta \Sigma_i \, v_{ij} = ( v_{ij} v_{ij}^\top \mid \delta \Sigma_i )$. Substituting \eqref{eq:dlogdet} and \eqref{eq:dinvquad} into \eqref{eq:logbeta}, the differential of $\beta_{ij}$ at $\Sigma_i$ along
$\delta \Sigma_i$ is
\begin{equation}\label{eq:dbeta-sigma}
\begin{aligned}
  {\beta_{ij}}_{\ast,\Sigma_i}(\delta \Sigma_i)
  =& \lim_{t \to 0} \tfrac{1}{t} \big[ \beta_{ij}(\Sigma_i + t \, \delta
  \Sigma_i) - \beta_{ij}(\Sigma_i) \big] \\
  =& -\tfrac{1}{2} \beta_{ij} \, ( B_{ij} \mid \delta \Sigma_i ) .
\end{aligned}
\end{equation}
By \eqref{eq:expt-push}, $\widetilde{\exp}_{\ast,\widetilde{\log}(L_i)}(\delta \ell_i) = \Phi_i(\delta \ell_i) \eqqcolon U$. Letting $\Omega(L) = L L^\top$ and $\Sigma(\Omega) = \Omega^{-1}$, we also have $\Omega_{\ast,L}(\delta L) = \delta L L^\top + L (\delta L)^\top$, and $\Sigma_{\ast,\Omega}(\delta \Omega) = -\Omega^{-1}(\delta \Omega)\Omega^{-1} = -\Sigma \delta \Omega \Sigma$. 

Using \eqref{eq:dbeta-sigma} and the chain rule with $\delta \Sigma_i = \Sigma_{\ast,\Omega_i} \circ \Omega_{\ast,L_i} \circ \widetilde{\exp}_{\ast,\widetilde{\log}(L_i)}(\delta \ell_i)$ and $\delta\Omega_i \coloneqq \Omega_{\ast,L_i}(U) = U L_i^\top + L_i U^\top$, with $P_{ij} = \Sigma_i B_{ij} \Sigma_i$ symmetric,
\begin{equation*}
\begin{aligned}
  {\beta_{ij}}_{\ast,\Sigma_i}(\delta \Sigma_i)
  =& \tfrac{1}{2} \beta_{ij} \big( B_{ij} \mid \Sigma_i \, \delta \Omega_i \,
  \Sigma_i \big) \\
  =& \tfrac{1}{2} \beta_{ij} \tr \big[ P_{ij} \big( U L_i^\top + L_i U^\top
  \big) \big]
  = \beta_{ij} \, ( P_{ij} L_i \mid U ) .
\end{aligned}
\end{equation*}
From \cref{lem:phi-adjoint}, $( P_{ij} L_i \mid \Phi_i(\delta \ell_i) ) = ( \Phi_i(P_{ij} L_i) \mid \delta \ell_i )$. As in the proof of \Cref{prop:chart-gen}, we can identify \eqref{eq:dbeta_ell}, in which $\Phi_i(P_{ij} L_i) = \lfloorm{P_{ij} L_i} + \DD(L_i) \DD(P_{ij} L_i)$; both $\Phi_i(P_{ij} L_i)$ and $\delta \ell_i$ are lower triangular, so
\eqref{eq:vecl-pairing} gives $\partial_{\nu_i} \beta_{ij} = \beta_{ij}
\vecl(\Phi_i(P_{ij} L_i))$.

Finally, exchanging $i$ and $j$ leaves $\Xi_{ij}$ and $B_{ij}$ unchanged and
reverses the sign of $\tilde{\mu}_{ij}$, hence of $v_{ij}$, which gives the
symmetric statements.
\end{proof}

\begin{prop}\label{prop:blocks}
With the coordinates ordered by type, $\hat\theta = (w, \mu, \nu)$, the blocks of $g$ are
\begin{equation}\label{eq:g-block}
\begin{aligned}
& [g_{ww}]_{ij} = \lambda_i \lambda_j \beta_{ij}, \quad
  [g_{w\mu}]_{ij} = \lambda_i \lambda_j \beta_{ij} v_{ij}^\top, \\
& [g_{\mu\mu}]_{ij} = \lambda_i \lambda_j \beta_{ij} B_{ij}, \quad
  [g_{w\nu}]_{ij} = \lambda_i \lambda_j \beta_{ij}
  \vecl ( \Phi_j(P_{ji} L_j) )^\top,
\end{aligned}
\end{equation}
where $P_{ji} = \Sigma_j B_{ij} \Sigma_j$, and, by the same product rule that
gives \eqref{eq:dbeta_mumu} its second term,
\begin{equation}\label{eq:g-block-high}
\begin{aligned}
{[g_{\mu\nu}]}_{ij} =& \ \lambda_i \lambda_j \beta_{ij} \big[
  -v_{ij} \, \vecl ( \Phi_j(P_{ji} L_j) )^\top + Z_{ij} \big] , \\
{[g_{\nu\nu}]}_{ij} =& \ \lambda_i \lambda_j \beta_{ij} \big[
  \vecl ( \Phi_i(P_{ij} L_i) ) \, \vecl ( \Phi_j(P_{ji} L_j) )^\top
  + Y_{ij} \big] ,
\end{aligned}
\end{equation}
with the Jacobians $Z_{ij} \coloneqq \partial_{\mu_i} \vecl ( \Phi_j(P_{ji}
L_j) )^\top$ and $Y_{ij} \coloneqq \partial_{\nu_i} \vecl ( \Phi_j(P_{ji}
L_j) )^\top$.\end{prop}

\begin{proof}
Using \Cref{lem:dbeta} in \eqref{eq:metric-reduce} of \Cref{lem:hessian} with $s_i$ ranging over $w_i,\mu_i,\nu_i$ and similarly for $\tilde{s}_j$ gives \eqref{eq:g-block}. The same holds for \eqref{eq:g-block-high} after a straightforward but tedious calculation.
\end{proof}
\subsection{The simplex constraint}\label{sec:constraint}
In \Cref{prop:chart-gen}, the tangent vectors $\{\partial_{w_i} p_\theta, \partial_{\mu_i} p_\theta, \partial_{\nu_i} p_\theta\}_{i=1}^{K}$ span one more dimension than the dimension of $T_{p_\theta} \GM{n}$. Notice that $\GM{n}$ is the regular zero set of $c(\theta) \coloneqq \sum_{i=1}^{K} \exp{w_i} - 1$. By definition, $T_{p_\theta} \GM{n}$ is exactly $\ker dc$, with $dc = \sum_i \lambda_i dw_i$; see also \cite[Section 1.5]{calin2014}, \cite[Section 2.3]{amari2016}. In this case, $\{\exp{w_i}\}_{i=1}^{K}$ belongs to an $n$-dimensional simplex $\Delta_n$. In particular, using \Cref{lem:ambient-diff}, let $W \in \LT{d+1}^{K}$ and let $\psi \coloneqq \hat{p}_{\ast,S}(W) = \sum_{i=1}^{K} (G_i \mid W_i )$, by linearity of $\hat{p}_{\ast,S}$, with weight increments
$\delta \lambda_i \coloneqq (W_i)_{11}$. When $W_i = \widetilde{\exp}_{\ast,\widetilde{\log}(S_i)}(\delta X_i)$ is the image of a chart increment $\delta s$ as in \eqref{eq:chart-direction}, \eqref{eq:expt-push} gives $\delta \lambda_i = \lambda_i\, \delta w_i$. Then
\begin{equation}\label{eq:mass}
  \int_{\Rbb^d} \psi \, dx = \sum_{i=1}^{K} \delta \lambda_i = \sum_{i=1}^{K} \lambda_i\, \delta w_i = dc(\delta s) ,
\end{equation}
so $T_{p_\theta} \GM{n}$ is the set of ambient tangent vectors that integrate to zero. Constraining $\lambda_{K} = 1 - \sum_{j < K} \lambda_j$, we recover a basis of $T_{p_\theta} \GM{n}$ which consists of \eqref{eq:dp_dmu} and \eqref{eq:dp_dnu} of all $K$ components together with the $K-1$ constrained weight tangent vectors (which is similar to \cite[Example 1.5.1]{calin2014} for fixed components $\{q_i\}_{i=1}^{K}$)
\begin{equation}\label{eq:weight-gen}
  \partial_{w_i} p_\theta |_c = \lambda_i (q_i - q_{K}), \quad i = 1, \dots, K-1 .
\end{equation}
Using the setting above, let $\tilde{\theta} \coloneqq (w_{1:K-1}, z)$, where $z$ collects the non-weight coordinates, and $E \coloneqq \partial \theta / \partial \tilde{\theta} \in \mathbb{R}^{N\times(N-1)}$ in rows $(w_{1:K-1}, w_{K}, z)$, columns $(w_{1:K-1}, z)$. Since $w_{K} = \log \big( 1 - \sum_{j < K} e^{w_j} \big)$, we have $\partial w_{K} / \partial w_i = -\lambda_i / \lambda_{K}$, and therefore,
\begin{subequations}
\begin{align}
E &= \left( \begin{smallmatrix} F & 0 \\ 0 & I_{N-K} \end{smallmatrix} \right), \quad
F \coloneqq \left( \begin{smallmatrix} I_{K-1} \\ -\lambda_{K}^{-1}
\lambda_{1:K-1}^\top \end{smallmatrix} \right), \quad \lambda^\top F = 0,
\label{eq:E} \\
\tilde g &\coloneqq E^\top g E,
\label{eq:gtilde}
\end{align}  
\end{subequations}
with $\lambda \coloneqq (\lambda_1, \dots, \lambda_{K})^\top$.  Notice that $E$ is full rank,  and hence $\tilde g = E^\top g E$  is invertible. With this, for a vector $\xi \in \Ltwo(\mathbb{R}^d)$ the projection of $\xi$ onto $T_{p_\theta}\GM{n}$ is given by $\Pi_{p_\theta} \xi = \sum_k \dot{\theta}_k \partial_k p_\theta$ (for $k \in \{w_i, \mu_i, \nu_i\}_{i=1}^{K}$), with
\begin{equation}\label{eq:normal-eq}
\dot\theta = E(E^\top g E)^{-1}E^\top b,
\end{equation}
and $b_k \coloneqq \langle \partial_k p_\theta, \xi \rangle$. 

 \section{Projecting the Fokker--Planck equation}
\label{sec:fp}

After deriving the explicit form of the metric in the previous section, in this section, we will derive the projection of the Fokker--Planck equation onto $T_{p_\theta}\GM{n}$. 
Let the state dynamics be given by the following It\^o SDE 
\begin{equation}\label{eq:sde}
  d x_t = f(x_t)\,dt + \varrho(x_t)\,dW_t,
\end{equation}
with $f:\Rbb^d\to\Rbb^d$, $\varrho:\Rbb^d\to\Rbb^{d\times d_w}$ and $a\coloneqq\varrho\varrho^\top$. The Kolmogorov backward operator corresponding to the SDE \eqref{eq:sde} and its adjoint are
\begin{equation}\label{eq:generator}
\begin{aligned}
  \mathcal{L}\phi &= f^\top\grad\phi + \tfrac12\,(a\mid\Hess\phi),\\
  \mathcal{L}^\ast p &= -\Div(f p) + \tfrac12\,\Div\big(\Div(a p)\big).
\end{aligned}
\end{equation}
If, for some $t \in \mathbb{R}$, $p_t = p_{\theta_t}\in\GM{n}$ and $\partial_t p_t = \mathcal{L}^\ast p_{\theta_t}\in\Ltwo(\mathbb{R}^d)$, the projection filter projects $\partial_t p_t$ orthogonally onto $T_{p_{\theta_t}}\GM{n}$, so $\theta_t$ obeys \eqref{eq:normal-eq} with $\xi = \mathcal{L}^\ast p_{\theta_t}$, and we obtain
\begin{equation}\label{eq:b-def}
\begin{aligned}
  b_k &= \langle \partial_k p_\theta, \mathcal{L}^\ast p_\theta\rangle
       = \langle \mathcal{L}(\partial_k p_\theta), p_\theta\rangle\\
      &= \sum_{j=1}^{K}\lambda_j\,
         \Ex{q_j}\!\left[\mathcal{L}(\partial_k p_\theta)\right].
\end{aligned}
\end{equation}
According to \cref{prop:chart-gen}, \eqref{eq:b-def} needs $\mathcal{L}(q_iv)$ only for $v = 1,x,xx^\top$. For sufficiently smooth functions $u,v$ in the domain of $\mathcal{L}$, we have the identities $\mathcal{L}(\exp(u)) = \exp(u)\big[f^\top \grad u + \frac{1}{2} (a\mid \Hess u + \grad u (\grad u)^\top) \big]$ and $\mathcal{L}(uv) = u\,\mathcal{L}v + (\mathcal{L}u)\,v + (\grad u)^\top a\,\grad v$. Using these identities, letting $\Omega_i = L_iL_i^\top$ and $r_i = x-\mu_i$, we recover
\begin{equation}\label{eq:kappa}
  \mathcal{L}q_i = q_i\kappa_i,\;\;
  \kappa_i \coloneqq -f^\top\Omega_i r_i
    + \tfrac12(a\mid \Omega_i r_i r_i^\top\Omega_i - \Omega_i),
\end{equation}
and
\begin{equation}\label{eq:Lqx_Lqxx}
  \begin{aligned}
    \mathcal{L}(q_i x) &= q_i\,(f - a\Omega_i r_i + \kappa_i x),\\
  \mathcal{L}(q_i xx^\top) &= q_i\big(fx^\top + xf^\top + a
    - a\Omega_i r_i x^\top\\
  &\quad - x r_i^\top \Omega_i a + \kappa_i xx^\top\big).
  \end{aligned}
\end{equation}
Lastly, the product of two Gaussian components $q_i q_j$ satisfies,
\begin{equation}\label{eq:product}
\begin{aligned}
  q_i q_j &= \beta_{ij}\,\bar q_{ij}, \quad \bar q_{ij} \coloneqq \mathcal{N}(\cdot\,; \bar\mu_{ij}, \bar\Sigma_{ij}),\\
  \bar\Sigma_{ij} &\coloneqq (\Omega_i + \Omega_j)^{-1}, \;\;
  \bar\mu_{ij} \coloneqq \bar\Sigma_{ij}(\Omega_i\mu_i + \Omega_j\mu_j).
\end{aligned}
\end{equation}
Using \eqref{eq:b-def}, \eqref{eq:kappa}, \eqref{eq:product}, with $\partial_k p_\theta$ from \Cref{prop:chart-gen}, we have the following result.
\begin{prop}\label{prop:rhs}
For each pair $(i,j)$ let $\bar q_{ij},\beta_{ij}$ be as in \eqref{eq:product} and let $c_{ij}\coloneqq \Ex{q_j}[\mathcal{L}(q_i)]$, $h_{ij}\coloneqq \Ex{q_j}[\mathcal{L}(q_i x)]$ and $Q_{ij}\coloneqq \Ex{q_j}[\mathcal{L}(q_i x x^\top)]$. Then
\begin{equation}\label{eq:expectation_simplified}
\begin{aligned}
  c_{ij} &= \beta_{ij}\Ex{\bar q_{ij}}[\kappa_i],\;\;
  h_{ij} = \beta_{ij}\Ex{\bar q_{ij}}[f - a\Omega_i r_i + \kappa_i x],\\
  Q_{ij} &= \beta_{ij}\Ex{\bar q_{ij}}\big[fx^\top + xf^\top + a + \kappa_i xx^\top\\
    &\quad - a\Omega_i r_i x^\top - x r_i^\top\Omega_i a\big],
\end{aligned}
\end{equation}
and, with
$R_{ij}\coloneqq Q_{ij} - h_{ij}\mu_i^\top - \mu_i h_{ij}^\top + c_{ij}\mu_i\mu_i^\top$,
the component $b_k$ for $k \in \{w_i, \mu_i, \nu_i\}_{i=1}^{K}$ is given by
\begin{equation}\label{eq:b-assembled}
\begin{aligned}
  b_{w_i} &= \lambda_i\sum_{j}\lambda_j c_{ij},\;\;
  b_{\mu_i} = \lambda_i\Omega_i\sum_{j}\lambda_j(h_{ij} - \mu_i c_{ij}),\\
  b_{\nu_i} &= \lambda_i\sum_{j}\lambda_j\,\vecl\!\left(c_{ij}I_d - \Phi_i(R_{ij}L_i)\right),
\end{aligned}
\end{equation}
and the projection filter equation is given by substituting $b$ above into \eqref{eq:normal-eq}.

\end{prop}

\begin{proof}
\Cref{eq:expectation_simplified} is obtained using \eqref{eq:kappa}, \eqref{eq:Lqx_Lqxx} and \eqref{eq:product}. Using \eqref{eq:b-def}, \Cref{prop:chart-gen}, and \eqref{eq:expectation_simplified} we obtain \eqref{eq:b-assembled}. 
Next, under \Cref{asm:regular} the $N$ ambient tangent vectors of \Cref{prop:chart-gen} are linearly independent in $\Ltwo(\Rbb^d)$, and hence the matrix $g$ is symmetric positive definite. Substituting $\xi = \mathcal{L}^\ast p_\theta$ in \eqref{eq:normal-eq} gives the desired projection filter equation.
\end{proof}

For polynomial $f$ and $a$ the integrands in \eqref{eq:expectation_simplified} are polynomial. Hence, the expectations are exact Gaussian moments, as \cite{armstrong2016} showed for univariate mixtures, and a sparse-grid quadrature of sufficient degree is exact. Otherwise the quantities computed by the quadrature are approximate. In the numerical study of \cref{sec:numerics} we use the stochastic Lorenz system, which has polynomial $f$ and $a$, and a re-entry model in which neither the drift nor the diffusion is polynomial. For the latter, we control the error via the sparse-grid quadrature level.

The projection discards the part of $\mathcal{L}^\ast p_\theta$ that is orthogonal to $T_{p_\theta}\GM{n}$. The next result measures what the projection leaves unexplained, explicitly and from the same pairwise products as \eqref{eq:expectation_simplified}.
\begin{prop}\label{prop:residual}
Let $f$ be continuously differentiable and $a$ twice continuously differentiable, with $f$, $a$ and these derivatives of at most polynomial growth, and let $\|\phi\|^2 \coloneqq \langle \phi, \phi\rangle$. Let
\begin{equation}\label{eq:residual}
  \mathcal{E} \coloneqq \big\| \mathcal{L}^\ast p_\theta - \Pi_{p_\theta} (\mathcal{L}^\ast p_\theta) \big\| ,
\end{equation}
with $\Pi_{p_\theta}$ the projection onto $T_{p_\theta}\GM{n}$. Then $\mathcal{E}^2 = \|\mathcal{L}^\ast p_\theta\|^2 - b^\top E (E^\top g E)^{-1} E^\top b$, with $b$ of \eqref{eq:b-assembled}, $g$ the metric of \cref{sec:metric}, and
\begin{equation}\label{eq:residual-norm}
\begin{aligned}
  \|\mathcal{L}^\ast p_\theta\|^2 &= \sum_{i,j=1}^{K} \lambda_i\lambda_j\beta_{ij}\,\Ex{\bar q_{ij}}[\chi_i\chi_j],\\
  \chi_i \coloneqq \frac{\mathcal{L}^\ast q_i}{q_i} &= -\Div f + \tfrac12\Div(\Div a) + (f - \Div a)^\top\Omega_i r_i\\
  &\quad + \tfrac12(a \mid \Omega_i r_i r_i^\top\Omega_i - \Omega_i).
\end{aligned}
\end{equation}
Here, $\bar q_{ij}$ and $\beta_{ij}$ are defined in \eqref{eq:product} and \eqref{eq:beta}, respectively. If $f$ and $a$ are polynomials, $\chi_i$ is a polynomial of degree at most $\max(\deg f + 1, \deg a + 2)$.
\end{prop}

\begin{proof}
From \eqref{eq:normal-eq}, $\Pi_{p_\theta} (\mathcal{L}^\ast p_\theta)=\sum_k \dot{\theta}_k \partial_k p_\theta$, so the definitions of $b$ and $g$ give $\langle \Pi_{p_\theta} (\mathcal{L}^\ast p_\theta), \mathcal{L}^\ast p_\theta\rangle = \dot\theta^\top b$ and $\|\Pi_{p_\theta} (\mathcal{L}^\ast p_\theta)\|^2 = \dot\theta^\top g\,\dot\theta$. Expanding the square in \eqref{eq:residual} by bilinearity gives $\mathcal{E}^2 = \|\mathcal{L}^\ast p_\theta\|^2 - 2\dot\theta^\top b + \dot\theta^\top g\,\dot\theta$, and with $\dot\theta$ of \eqref{eq:normal-eq} both $\dot\theta^\top b$ and $\dot\theta^\top g\,\dot\theta$ equal $b^\top E (E^\top g E)^{-1} E^\top b$, which gives the first identity.
Now, by \eqref{eq:gm} and the linearity of $\mathcal{L}^\ast$, $\|\mathcal{L}^\ast p_\theta\|^2 = \sum_{i,j=1}^{K} \lambda_i\lambda_j \langle \mathcal{L}^\ast q_i, \mathcal{L}^\ast q_j \rangle$. Since $\grad q_i = -q_i\Omega_i r_i$ and $\Hess q_i = q_i(\Omega_i r_i r_i^\top\Omega_i - \Omega_i)$, the drift term of \eqref{eq:generator} gives $-\Div(f q_i) = q_i(-\Div f + f^\top\Omega_i r_i)$ and, the diffusion matrix $a$ being symmetric, its diffusion term gives
\begin{equation*}
\begin{aligned}
  \tfrac12\Div\big(\Div(a q_i)\big) &= \tfrac12 q_i\Div(\Div a) + (\Div a)^\top\grad q_i\\
  &\quad + \tfrac12(a \mid \Hess q_i),
\end{aligned}
\end{equation*}
so that $\mathcal{L}^\ast q_i = q_i\chi_i$. By the growth assumption each $q_i\chi_i$ is square integrable, and \eqref{eq:product} turns each $\langle q_i\chi_i, q_j\chi_j\rangle$ into $\beta_{ij}\Ex{\bar q_{ij}}[\chi_i\chi_j]$.
For polynomial $f$ and $a$ the four terms of $\chi_i$ have degrees at most $\deg f - 1$, $\deg a - 2$, $\max(\deg f + 1, \deg a)$ and $\deg a + 2$, so $\chi_i\chi_j$ has degree at most $2\max(\deg f + 1, \deg a + 2)$.
\end{proof}

 \section{Implementation}
\label{sec:implementation}
We implemented the projection filter fully in JAX~\cite{jax2018}. In particular, for the projected Fokker--Planck
equation \eqref{eq:normal-eq}, the blocks $g_{ij}$ of \eqref{eq:metric-reduce} are evaluated in the closed form of \cref{prop:blocks}, from quantities computed once per component. For $b$ in \eqref{eq:b-assembled}, we evaluate its entries \eqref{eq:expectation_simplified} on a nested sparse grid $\{\eta^{(l)}\}_{l=1}^{N_q}$ for $\mathcal{N}(0, I_d)$, which is transformed via $x^{(l)} = \bar\mu_{ij} + \bar C_{ij}\, \eta^{(l)}$ for every pair, with $\bar C_{ij}$ the lower-triangular Cholesky factor of $\bar\Sigma_{ij}$. We then compute \eqref{eq:b-assembled} from the moments of the drift and the diffusion centered at the means of the two components. The drift and the diffusion are evaluated once on the nodes of the pair $(i, j)$, and the moments centered at $\mu_i$ and at $\mu_j$, which enter the entries of $b$ of component $i$ and of component $j$, respectively, both come from one weighted sum over these nodes.
The sparse grid is built from the univariate rules of Genz and Keister \cite{genz1996}, the analogue of Gauss--Patterson quadrature for the Gaussian weight on the real line. Unlike Gauss--Hermite nodes, Genz--Keister nodes are nested, in that each of the rules with $1, 3, 9, 19$ and $35$ nodes contains the nodes of the preceding ones. They are exact to degrees $1, 5, 15, 29$ and $51$, respectively.  The nestedness of the Genz--Keister rules makes them well suited to the Smolyak construction \cite{gerstner1998}; see also \cite{petras2003}. Following \cite{heiss2008}, position $i$ of the univariate sequence is occupied by the smallest Genz--Keister rule exact to degree at least $2i-1$, so that the sparse grid of level $L$ integrates every polynomial of total degree at most $2L+1$ exactly and does so with the fewest nodes of the family. In $d = 5$, the levels $2$ to $6$ have $51$, $161$, $481$, $1\,233$ and $2\,553$ nodes. Two standard facts about the Smolyak construction account for the moderate growth of this cost with the dimension. For fixed level the number of nodes grows only polynomially in the dimension, of order $d^L$ \cite{novak1999,petras2003}, whereas the tensor product of the same univariate rules grows exponentially, the tensor product of the $9$-node rule having $9^5 = 59\,049$ points in $d = 5$ compared with the $1\,233$ nodes of level $5$. For fixed dimension and increasing level, an integrand with bounded mixed derivatives of order $r$ is integrated with an error of order $N_q^{-r} (\log N_q)^{(d-1)(r+1)}$, where $N_q$ is the number of nodes of the sparse grid \cite{wasilkowski1995,novak1996,gerstner1998,bungartz2004}. This is in contrast to the $N_q^{-r/d}$ error of the tensor grid. For the projected Fokker--Planck equations, the integrands of \eqref{eq:expectation_simplified} are the drift and diffusion of the model multiplied by polynomials in $x$ under the product Gaussian, the highest being $\kappa_i x x^\top$ with $\kappa_i$ of \eqref{eq:kappa}. Hence, for polynomial $f$ and $a$ the level-$L$ grid is exact as soon as $2L + 1 \ge \max(\deg f + 3, \deg a + 4)$. For the non-polynomial drift and diffusion of \cref{sec:results-long}, these rates do not apply directly, since the integrands do not have bounded mixed derivatives on $\Rbb^d$.  \section{Numerical studies}\label{sec:numerics}
We apply the proposed technique to two benchmarks. For the first benchmark, we choose the stochastic Lorenz dynamics \cite{lorenz1963}, where the state is three-dimensional but the evolution is chaotic, so that even a Gaussian initial density evolves into a spiral-shaped density that is hard to approximate, even for adaptive splitting-and-merging Gaussian mixture filters; see \cite{kim2026}. The second is the state estimation of an atmospheric re-entry vehicle, a common application of nonlinear continuous-discrete filtering, where we first compare the proposed projected Fokker--Planck equation against the predictions of other Gaussian-mixture methods and then use radar measurements for the complete continuous-discrete filtering benchmark.

Both examples start from a single Gaussian density. Since \cref{asm:regular} requires the components to be pairwise distinct, the projected Fokker--Planck equation of \cref{prop:rhs}, which we denote by GM-$\Ltwo$, is initialized from a density dominated by the initial Gaussian of the study, $p_0 = \mathcal{N}(\mu, \Sigma)$, to which $K-1$ Gaussian components of negligible weight are added around it,
\begin{equation}\label{eq:satellites}
  p_0^{(K)} = (1-\epsilon)\, \mathcal{N}(\mu,\Sigma) + \sum_{i=1}^{K-1}
  \tfrac{\epsilon}{K-1}\, \mathcal{N}(\mu_i,\Sigma), \quad \mu_i = \mu + 2\,C u_i.
\end{equation}
Here, we choose $\epsilon = 10^{-2}$, $CC^\top = \Sigma$ and $u_i \in \mathbb{R}^d$ fixed unit vectors. The projected system is integrated by the adaptive Tsit5 scheme with relative tolerance $10^{-6}$ and absolute tolerance $10^{-9}$.

We compare the projected Fokker--Planck equation against two families of Gaussian-mixture predictors. The first consists of the continuous-discrete Gaussian-sum filter (GSF) whose components are propagated by the extended Kalman moment equations (EKF--GSF), and the sigma-point GSF whose sigma points are those of the tensor product of an order-$5$ Gauss--Hermite quadrature with $5^5 = 3\,125$ nodes, which we denote by SP--GSF. Both fix the component weights throughout the propagation. We use this first family in the re-entry studies only.

The second family adapts the number of components during the propagation. Its three members were designed for continuous-time stochastic dynamics and are started from $p_0$.
\begin{enumerate}
  \item The directional splitting method of \cite{zanetti2025} (DS--KL). In DS--KL, each component is propagated by both the extended Kalman and the Gaussian second-order moment equations. When the Kullback--Leibler divergence of the second-order prediction from the linearized one reaches a prescribed limit, the component is split into three, preserving its mean and covariance, along the direction of largest nonlinearity of the drift weighted by the component variance.
  \item The prediction step of the adaptive Gaussian-mixture extended Kalman filter of \cite{schneiderheinze2026} (AGM--EKF). In AGM--EKF, before an extended Kalman prediction over the whole interval, each component is split into three, recursively up to four times, while its weight times a whitened measure of the second-order nonlinearity of the flow exceeds a limit, along the direction of \cite{kulik2026}. After it, the components with the smallest bound of \cite{runnalls2007} on the Kullback--Leibler divergence caused by their merger are combined, repeatedly, until at most a prescribed number $N_c$ of components remain. All settings are those of \cite[Table 3]{schneiderheinze2026}.
  \item The adaptive split--combine Gaussian mixture filter of \cite[Section 2.3]{kim2026} (AMF). Here, each component is propagated by level-set equations, under a local linear approximation, that use the drift only at the mean plus and minus the columns of a square root of its covariance. After every interval, a component whose largest relative linearization error along these columns exceeds a limit is split into three along that column until all components pass, components of weight below a second limit are removed, and components in the same grid cell are merged; see \cite[Algorithms 2 and 3]{kim2026}. All settings are those of \cite{kim2026} for the Lorenz system.
\end{enumerate}
We implemented the second family above from the algorithms described in \cite{zanetti2025,schneiderheinze2026,kim2026}. All of them follow the settings of these references except for the following. In DS--KL, the higher-order predictor is the Gaussian second-order filter, the only one whose equations \cite{zanetti2025} give, its moments are the ones split and reported, and our implementation stops splitting at $512$ components. In AGM--EKF, the flow, its first and second derivatives and the process noise are integrated as differential equations along the mean, whereas \cite{schneiderheinze2026} use differential algebra and Van Loan's method. In AMF, components are tested, split and combined at the end of every interval $\tau = 0.01$, whereas \cite{kim2026} split during the propagation and give no interval, the grid cells are cubes of volume $13$, the value the authors give for the Lorenz system, and the linearization error is measured with the Euclidean norm of the drift. The recursion, the multivariate split and the variance-preserving univariate split library of AGM--EKF are those of pyest \cite{legrand2025pyest}.

We use three metrics to assess the accuracy of the proposed method and the benchmarks.
\begin{enumerate}
  \item The mean and covariance discrepancies against the reference particle-filter sample. Writing $\hat\mu_t$ and $\hat\Sigma_t$ for the sample mean and covariance of the reference particles at time $t$, and $\mu_p(t)$ and $\Sigma_p(t)$ for the mean and covariance of a propagated density $p$, the whitened discrepancies are
  \begin{equation}\label{eq:whitened}
  e_\mu(t) \coloneqq \big| \hat\Sigma_t^{-1/2} (\mu_p(t) - \hat\mu_t) \big|,
  e_\Sigma(t) \coloneqq \big\| \hat\Sigma_t^{-1/2} (\Sigma_p(t) - \hat\Sigma_t) \hat\Sigma_t^{-1/2} \big\|_F
\end{equation}
  \item The cross-entropy (CE) $-\frac{1}{N_p}\sum_{i=1}^{N_p} \log p(x^{(i)})$ over the particles $\{x^{(i)}\}_{i=1}^{N_p}$.
  \item The sliced Wasserstein-1 distance \cite{bonneel2015}
\begin{equation}\label{eq:sw1}
  \SW(p, q) \coloneqq \int_{S^{d-1}} \mathrm{W}_1(u_* p,\, u_* q)\, d\omega(u),
\end{equation}
the average over uniform directions $u$ of the one-dimensional distance $\mathrm{W}_1$ between the projected distributions $u_* p$ and $u_* q$, compares the distributions themselves. Here $\omega$ is the uniform probability measure on the unit sphere $S^{d-1} \subset \Rbb^d$, $u_* p$ is the distribution of $u^\top x$ for $x \sim p$, and for two distributions on $\Rbb$ with cumulative distribution functions $F_1$ and $F_2$, $\mathrm{W}_1 = \int_{\Rbb} |F_1(s) - F_2(s)|\, ds$.
\end{enumerate}
Since the reference is a sample, no propagated density can be resolved against it below the sampling error of the reference itself. For the moments this error is $\sqrt{d/N_p}$ and $\sqrt{d(d+1)/N_p}$, listed for Monte Carlo in \cref{tab:lorenz,tab:reentry5d}. For $\SW$ we use the \emph{split-half resolution}
\begin{equation}\label{eq:sw1-res}
  \SW^{\mathrm{res}} \coloneqq \SW(\hat \pi_I, \hat \pi_J),
\end{equation}
where $\hat \pi_I \coloneqq (2/N_p) \sum_{i \in I} \delta_{x^{(i)}}$ is the empirical distribution of a subset $I$ of the particles and $I$, $J$ are the two halves in the order the sampler emits them.

\subsection{Propagation on the stochastic Lorenz system}\label{sec:lorenz}
We consider the stochastic Lorenz system \cite{lorenz1963} in the form used in \cite{kim2026},
\begin{equation}\label{eq:lorenz_sde}
\begin{aligned}
  dx_{1,t} &= \sigma (x_{2,t} - x_{1,t})\,dt + \sqrt{q}\,dW_{1,t}, \\
  dx_{2,t} &= \big(x_{1,t} (\rho - x_{3,t}) - x_{2,t}\big)\,dt + \sqrt{q}\,dW_{2,t}, \\
  dx_{3,t} &= (x_{1,t} x_{2,t} - \beta x_{3,t})\,dt + \sqrt{q}\,dW_{3,t},
\end{aligned}
\end{equation}
with $\sigma = 3$, $\rho = 26.5$, $\beta = 1$ and $q = 0.4$. Observe that the drift is quadratic, so the expectations of \cref{prop:rhs} are integrals of polynomials against Gaussians. We start from the Gaussian $p_0 = \mathcal{N}(\mu_0, 0.8^2 I_3)$, where $\mu_0 = (-1.287, -1.256, 18.843)$ is chosen so that two time units later the density has two lobes. We propagate the SDE \eqref{eq:lorenz_sde} until $t_f = 2$. The reference is $500\,000$ particles propagated by the Heun scheme with the step $0.01$, similar to \cite{kim2026}. The right-hand side $b$ of \eqref{eq:b-assembled} and the residual of \cref{prop:residual} are evaluated on the Genz--Keister grid at level $3$, which is exact for both, since for the quadratic drift and the constant diffusion the integrands of \eqref{eq:expectation_simplified} have total degree at most $5$ and those of \eqref{eq:residual-norm} at most $6$, below the degree $7$ of level $3$. 
GM-$\Ltwo$ is initialized with the density \eqref{eq:satellites} with $K = 16$ and $K = 32$. In addition to the metrics above, we report the measure of \cite{kim2026}, the $L^1$ distance between the marginal density of each state and the histogram of the particles, averaged over the three states.

\begin{table}[t]
\centering
\caption{Lorenz propagation performance comparison at $t_f = 2$. $L^1$ is the distance between the marginal densities and the histogram of the particles, averaged over the three states. The last row gives the sampling error of the reference itself, for $L^1$ and $\SW$ between its two halves; see \eqref{eq:sw1-res}.}
\label{tab:lorenz}
\scriptsize
\setlength{\tabcolsep}{2.6pt}
\begin{tabular}{lrrrrrrr}
\toprule
method & $K$ & Time(s) & $e_\mu(t_f)$ & $e_\Sigma(t_f)$ & $L^1$ & $\mathrm{CE}$ & $\SW(t_f)$ \\
\midrule
GM-$\Ltwo$ & 16 & 3.1 & 0.125 & 0.224 & 0.136 & 6.354 & 0.549 \\
GM-$\Ltwo$ & 32 & 17.5 & 0.039 & 0.081 & 0.053 & 5.677 & 0.219 \\
\midrule
AMF & $1 \to 62$ & 0.46 & 0.165 & 0.414 & 0.148 & 5.616 & 0.471 \\
AGM--EKF & $1 \to 30$ & 0.49 & 0.284 & 3.005 & 0.523 & 6.832 & 2.927 \\
DS--KL & $1 \to 511$ & 281 & 0.188 & 0.304 & 0.624 & 7.974 & 2.039 \\
\midrule
Monte Carlo & -- & 2.3 & $2.4 \times 10^{-3}$ & $4.9 \times 10^{-3}$ & 0.033 & -- & 0.045 \\
\bottomrule
\end{tabular}
\end{table}

\begin{figure}
\centering
\includegraphics[width=\columnwidth]{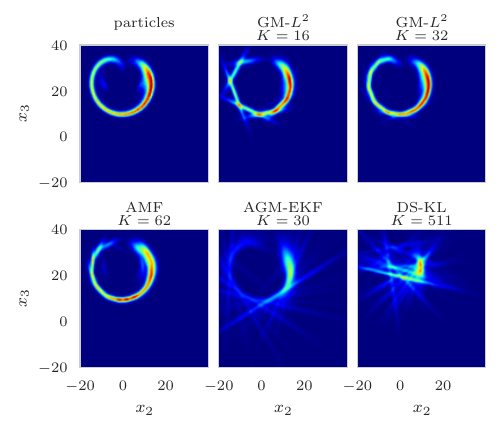}
\caption{Lorenz system at $t_f = 2$. Joint density of $x_2$ and $x_3$ of the reference particles and of every propagated mixture on the axes of Fig.~9 of \cite{kim2026}, all panels on the color scale of the particles; $K$ is the final number of components.}
\label{fig:lorenz}
\end{figure}

\begin{figure}[t]
\centering
\includegraphics[width=\columnwidth]{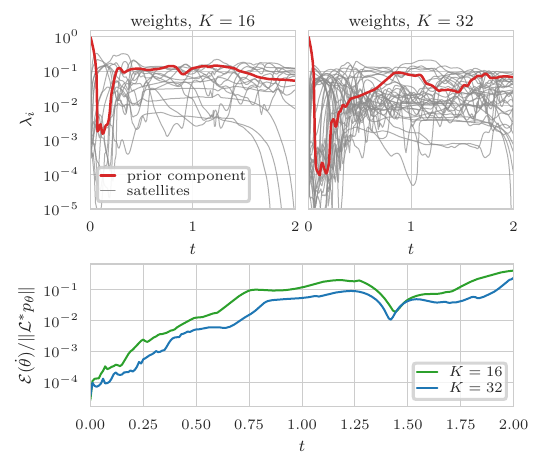}
\caption{Lorenz system. Top, the mixing weights of the projected mixtures with $K = 16$ and $K = 32$, the component of $p_0$ in \eqref{eq:satellites} bold and the satellites thin. Bottom, the relative residual $\mathcal{E}/\|\mathcal{L}^\ast p_\theta\|$ of \cref{prop:residual} along both propagations.}
\label{fig:lorenz-residual}
\end{figure}

The results are given in \cref{tab:lorenz} and the joint density of $x_2$ and $x_3$ in \cref{fig:lorenz}. With thirty-two components, GM-$\Ltwo$ is the closest to the reference in every measure except the cross-entropy, with $\SW = 0.219$, an $L^1$ distance of $0.053$, and $e_\mu$ and $e_\Sigma$ of $0.039$ and $0.081$. Further, GM-$\Ltwo$ with $K = 32$ resolves the inner edge of the ring and the second lobe, which GM-$\Ltwo$ with $K = 16$ represents only by a few elongated components. However, GM-$\Ltwo$ with $K = 32$ needs $17.5$\,s to complete the simulation. Of the adaptive methods, AMF is by far the closest to the reference in $L^1$, cross-entropy and $\SW$, although DS--KL has the smaller $e_\Sigma$, $0.304$ against $0.414$. From the single Gaussian it ends with sixty-two components, with which it is better than GM-$\Ltwo$ with $K = 16$ in $\SW$, $0.471$ against $0.549$, and in cross-entropy, in which it attains the lowest value of the table. It is comparable in $L^1$, $0.148$ against $0.136$, and worse in $e_\mu$ and $e_\Sigma$. AMF completes the computation in $0.46$\,s. 
Its interval $\tau$ matters, though. With $\tau = 0.1$ it ends with eighty-nine components at $\SW = 0.63$, and with $\tau = 0.5$ with $262$ components at $\SW = 2.1$. AGM--EKF, which splits once before the whole prediction, ends with thirty components that are too wide for the Lorenz attractor. DS--KL splits so often along this flow that it reaches $511$ components, the most that the cap of $512$ of our implementation admits since every split adds two components, between $t = 0.7$ and $t = 0.8$, after which no component may split and each is carried by its second-order predictor through more than $1.2$ time units of strong nonlinearity, so that its density at $t_f$ is a bundle of streaks.

\Cref{fig:lorenz-residual} shows how the projected mixtures reach these densities. Within the first $0.12$ time units, the weight of the initially dominant component of $p_0^{(K)}$ falls from $0.99$ to $1.5 \times 10^{-3}$ for $K = 16$ and to $9.6 \times 10^{-5}$ for $K = 32$. Meanwhile, several satellite components grow to more than $5\%$ each, so that the components of negligible initial weight carry the approximation.
For $K = 16$, the relative residual of \cref{prop:residual} (\cref{fig:lorenz-residual}, bottom) stays below $2\%$ until $t = 0.61$ and grows as the density folds onto the attractor, to $0.42$ at $t_f$. Doubling the number of components to $K = 32$ reduces its mean over the window by a factor of $2.5$, from $0.096$ to $0.039$.

\subsection{Propagation of the re-entry vehicle}\label{sec:results-long}
Next, we consider the re-entry model in which positions are normalized by $R_0 = 6374$\,km, velocities by $V_0 = \sqrt{GM_\oplus/R_0} = 7.9079$\,km/s, with $GM_\oplus$ the gravitational parameter of the Earth, and the ballistic coefficient, assumed unknown, is appended as the fifth state $x_5$,
\begin{equation}\label{eq:reentry_sde}
\begin{aligned}
  dx_{i,t} =& \gamma x_{i+2,t}\,dt, \qquad dx_{5,t} = \sqrt{q_3}\,dW_{3,t}, \\
  dx_{i+2,t} =& (D_t x_{i+2,t} + \tilde G_t x_{i,t})\,dt
             + (\sigma_i/V_0)\,dW_{i,t} \\
             &+ \sqrt{q_D}\, D_t x_{i+2,t}\,dW_{D,t},
\end{aligned}
\end{equation}
with $i = 1,2$. The constants, taken from \cite{julier2004,sarkka2007}, are $\gamma = V_0/R_0$, the inverse-square gravity $\tilde G_t = -\gamma/\hat R^3$ and the exponential-atmosphere drag $D_t = b_0 e^{x_5} \exp\!\big(\tfrac{R_0}{H_0}(1 - \hat R)\big) V_0 \hat V$, in the normalized radius $\hat R = (x_{1,t}^2 + x_{2,t}^2)^{1/2}$ and speed $\hat V = (x_{3,t}^2 + x_{4,t}^2)^{1/2}$, with $b_0 = -0.59783$\,km$^{-1}$, $H_0 = 13.406$\,km, $\sigma_i^2 = 2.4064 \times 10^{-4}$\,km$^2$/s$^3$ and $q_3 = 10^{-5}$\,s$^{-1}$. The last term of $dx_{i+2,t}$ in \eqref{eq:reentry_sde}, which we add to the model, is a relative fluctuation of the atmospheric density that scales the drag acceleration \cite{wright2004}, so that the diffusion depends on the state. We take $q_D = 0.05$\,s, which is the order of gravity-wave density fluctuations of about $15\%$ \cite{fritts1993} crossed in about a second. Since the algorithms of AMF, DS--KL and AGM--EKF do not account for a state-dependent diffusion, we evaluate their noise matrix at each component mean.

The initial density is chosen as $p_0 = \mathcal{N}(\mu_0,\Sigma_0) \otimes \mathcal{N}(0,1)$ \cite{sarkka2007}, given in the dimensionless state of \eqref{eq:reentry_sde} by
$\mu_0 = (1.0198,\, 0.05478,\, -0.2288,\, -0.8595)$, and
$\Sigma_0 = \diag(\sigma_r^2, \sigma_r^2, \sigma_v^2, \sigma_v^2)$ with $\sigma_r = 10\,\mathrm{km}/R_0 = 1.57 \times 10^{-3}$ and
$\sigma_v = 0.1\,\mathrm{km/s}/V_0 = 1.26 \times 10^{-2}$.

We take $K = 8$ in \eqref{eq:satellites} and propagate over $t_f = 32$\,s in the standardized state, the dimensionless state of \eqref{eq:reentry_sde} centered at the prior mean and scaled by the prior standard deviations, in which $\SW$ is also evaluated. The reference is $2^{20} = 1\,048\,576$ particles propagated by the stochastic Heun scheme on the Stratonovich form of \eqref{eq:reentry_sde} with a step of $1.25 \times 10^{-3}$\,s.
EKF--GSF and SP--GSF are started from the single Gaussian $p_0$ and from the mixture \eqref{eq:satellites} with $K = 8$. We also test a case where SP--GSF is started from the split of $p_0$ into nine components along $x_5$, using a univariate split library of the type of \cite{demars2013} that preserves the mean and the covariance of $p_0$. On this model AMF uses $\tau = 1$\,s, with the weight threshold $10^{-4}$ and cells of side $0.5$.

Since neither the drift nor the diffusion is polynomial, the right-hand side $b$ of \eqref{eq:b-assembled} is evaluated on the nested Genz--Keister grid of \cref{sec:implementation} at level $6$. To check that the selected sparse-grid level suffices, the case $K = 8$ was also propagated at level $5$. 
Against level $6$, with $2\,553$ nodes, level $5$ differs by at most $1.9 \times 10^{-4}$ in $e_\mu$ and $6.8 \times 10^{-4}$ in $e_\Sigma$ in \eqref{eq:whitened} taken along the whole trajectory. In what follows, all reported numbers are obtained at level $6$.

\begin{figure}
\centering
\includegraphics[width=\columnwidth]{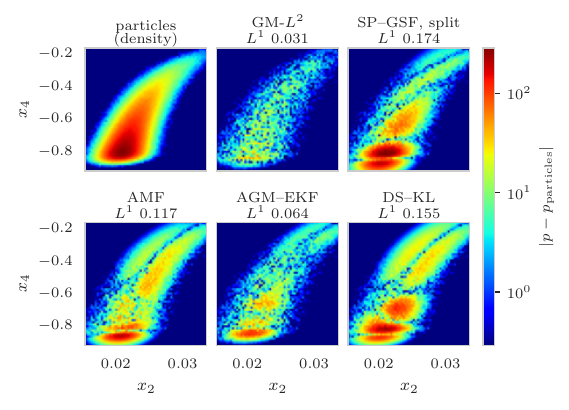}
\caption{Joint density of $x_2$ and $x_4$ at $t_f = 32$\,s in the dimensionless state of \eqref{eq:reentry_sde}, on logarithmic color scales. Top left, the density of the reference particles. The other panels show the absolute error of five of the methods of \cref{tab:reentry5d} against the particle histogram on $60 \times 60$ bins, with the $L^1$ distance above each panel.}
\label{fig:pair5d}
\end{figure}

\begin{figure}
\centering
\includegraphics[width=\columnwidth]{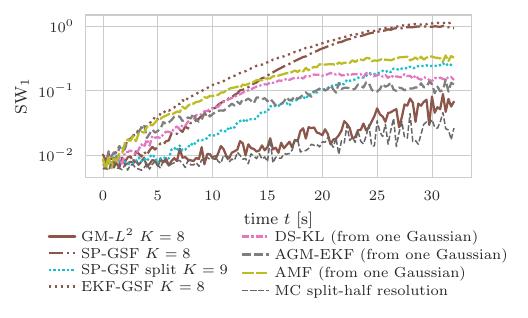}
\caption{Five-state re-entry, $t_f = 32$\,s. Sliced Wasserstein-1
distance \eqref{eq:sw1} of each propagated density to the reference particles against
time; dashed, the split-half resolution.}
\label{fig:sw15d}
\end{figure}

\begin{figure}
\centering
\includegraphics[width=\columnwidth]{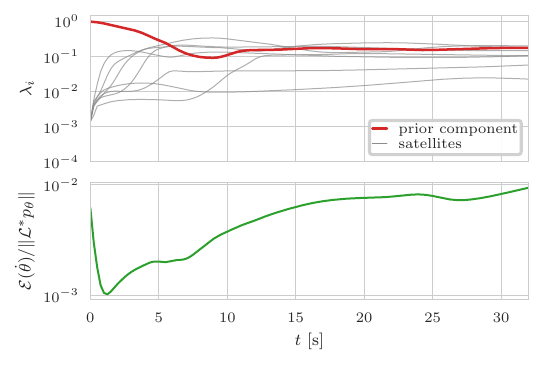}
\caption{Mixing weights of the projected eight-component mixture over the $32$\,s window, the component of $p_0$ in
\eqref{eq:satellites} bold (top), and the relative residual of \cref{prop:residual} evaluated on the grid of level $6$
(bottom).}
\label{fig:weights5d}
\end{figure}

\begin{table}[t]
\centering
\caption{Re-entry propagation performance comparison at $t_f=32$\,s. The column ``init.'' gives the initial density, the mixture \eqref{eq:satellites} (sat.), the single Gaussian $p_0$ or its nine-component split along $x_5$.}
\label{tab:reentry5d}
\scriptsize
\setlength{\tabcolsep}{2.6pt}
\begin{tabular}{llrrrrrr}
\toprule
method & init. & $K$ & Time(s) & $e_\mu(t_f)$ & $e_\Sigma(t_f)$ & $\mathrm{CE}$ & $\SW(t_f)$ \\
\midrule
GM-$\Ltwo$ & sat. & 8 & 17 & 0.035 & 0.131 & 7.285 & 0.082 \\
\midrule
SP--GSF & sat. & 8 & 0.42 & 0.047 & 0.978 & 9.907 & 0.938 \\
SP--GSF & split & 9 & 0.29 & 0.009 & 0.234 & 7.795 & 0.252 \\
EKF--GSF & sat. & 8 & $5.0 \times 10^{-4}$ & 0.810 & 0.953 & 9.405 & 1.098 \\
\midrule
DS--KL & $p_0$ & $1 \to 59$ & 1.6 & 0.048 & 0.263 & 7.494 & 0.148 \\
AGM--EKF & $p_0$ & $1 \to 12$ & 0.11 & 0.066 & 0.096 & 7.320 & 0.107 \\
AMF & $p_0$ & $1 \to 128$ & 0.33 & 0.227 & 0.282 & 7.636 & 0.304 \\
\midrule
Monte Carlo & -- & -- & 3015 & $2.2 \times 10^{-3}$ & $5.3 \times 10^{-3}$ & -- & 0.0090 \\
\bottomrule
\end{tabular}
\end{table}
The results are given in \Cref{tab:reentry5d}. Started from the mixture \eqref{eq:satellites}, SP--GSF and EKF--GSF remain at single-Gaussian accuracy in $\SW$ and in the moments, $\SW = 0.938$ and $1.098$ against $0.940$ and $1.121$ when started from the single Gaussian $p_0$, 
because their weights do not evolve; the satellites lower only their cross-entropy. GM-$\Ltwo$, by contrast, recomputes the weights, so that components of initially negligible weight come to contribute substantially to the approximation, as \Cref{fig:weights5d} shows, and it reaches $\SW = 0.082$, less than a tenth of that of the eight-component SP--GSF. The relative residual of \cref{prop:residual} falls to about $10^{-3}$ within the first second, as the satellites take up weight, and then grows to $9.4 \times 10^{-3}$ at $t_f$, staying below $10^{-2}$ over the window. SP--GSF becomes effective once it is started from the split of $p_0$. From the nine-component split, SP--GSF reaches $\SW = 0.252$ and the smallest $e_\mu$ of the table, while GM-$\Ltwo$ remains closer to the reference in $\SW$, $e_\Sigma$ and cross-entropy.
Of the three adaptive methods, AGM--EKF is the closest to the reference in every column except $e_\mu$, in which DS--KL is closer, $0.048$ against $0.066$. It splits $p_0$ into up to thirty-one components before the prediction and keeps twelve, with which it attains a cross-entropy close to that of GM-$\Ltwo$, the smallest $e_\Sigma$ of the table, and $\SW = 0.107$, while finishing in only $0.11$\,s.
DS--KL splits twenty-nine times and ends with fifty-nine components, at $\SW = 0.148$ and with $e_\Sigma$ twice that of GM-$\Ltwo$. AMF ends with $128$ components at $\SW = 0.304$. \Cref{fig:sw15d} shows GM-$\Ltwo$ closest to the reference from about $6$\,s to the end of the window, before which it and the closest benchmark differ by at most $0.004$, at the level of the split-half resolution, and the split SP--GSF ahead of the adaptive methods until about $16$\,s. \Cref{fig:pair5d} shows the joint density of $x_2$ and $x_4$ of the reference together with the absolute error of each method. The error of GM-$\Ltwo$ is the smallest, with an $L^1$ distance of $0.031$ against $0.064$ to $0.174$ for the other methods shown, and it is spread over the support like sampling noise, whereas the other methods fail to capture the sharp lower edge of the density and its tail.

In terms of simulation time, GM-$\Ltwo$ is slower than every Gaussian-mixture method of \cref{tab:reentry5d}, and slower than AMF and AGM--EKF in the previous subsection, which highlights a limitation of the proposed projection filter. Propagating \eqref{eq:normal-eq} remains relatively expensive, even with Genz--Keister sparse-grid quadrature.

 \subsection{Continuous-discrete filtering of the re-entry vehicle by radar}
\label{sec:filter}
\begin{table*}\centering
\caption{Radar filtering of the re-entry model with the drag noise of \eqref{eq:reentry_sde} over one hundred realizations, four measurements $16$\,s apart. The column ``init.'' gives the initial density as in \cref{tab:reentry5d} and $K$ the number of components, for the adaptive methods from the single initial Gaussian to the largest number of components in a predicted or updated mixture over the four cycles and the hundred realizations.}
\label{tab:filter}
\scriptsize
\newcommand{\mq}[2]{\begin{tabular}[t]{@{}c@{}}#1\\ {[}#2{]}\end{tabular}}
\begin{tabular}{lllcccc}
\toprule
filter & init. & $K$ & $k = 1$ & $k = 2$ & $k = 3$ & $k = 4$ \\
\midrule
GM-$\Ltwo$ & sat. & $8$ & \mq{\textbf{0.009}}{0.008, 0.011} & \mq{\textbf{0.062}}{0.054, 0.071} & \mq{\textbf{0.010}}{0.007, 0.015} & \mq{\textbf{0.004}}{0.003, 0.006} \\
\midrule
SP--GSF & split & $9$ & \mq{0.116}{0.097, 0.124} & \mq{0.107}{0.077, 0.129} & \mq{0.068}{0.052, 0.079} & \mq{0.014}{0.011, 0.018} \\
\midrule
DS--KL & $p_0$ & $1$ to $73$ & \mq{0.111}{0.099, 0.123} & \mq{0.174}{0.152, 0.187} & \mq{0.058}{0.045, 0.078} & \mq{0.012}{0.009, 0.017} \\
AGM--EKF & $p_0$ & $1$ to $18$ & \mq{0.049}{0.045, 0.053} & \mq{0.080}{0.065, 0.090} & \mq{0.063}{0.049, 0.074} & \mq{0.010}{0.006, 0.016} \\
AMF & $p_0$ & $1$ to $63$ & \mq{0.231}{0.163, 0.294} & \mq{0.201}{0.120, 0.352} & \mq{0.090}{0.044, 0.186} & \mq{0.026}{0.012, 0.044} \\
\midrule
resolution & -- & -- & \mq{0.010}{0.009, 0.012} & \mq{0.022}{0.018, 0.028} & \mq{0.013}{0.009, 0.020} & \mq{0.007}{0.004, 0.010} \\
\bottomrule
\end{tabular}
\end{table*}

We further apply the proposed method to the filtering problem of the re-entry vehicle. This results in a GM-$\Ltwo$ projection filter which adds a Bayesian update to the propagation of \cref{sec:fp} at every measurement time. A measurement $y = h(x) + \zeta$ with $\zeta \sim \mathcal{N}(0, \Sigma_\zeta)$ arrives at each of the times $t_k = k \Delta t$, and between them the density is propagated as in \cref{sec:numerics}. The dynamics are those of \eqref{eq:reentry_sde}, and every filter starts from the initial density it was given in \cref{sec:results-long}. For the filtering application, we use eight components for GM-$\Ltwo$, started from \eqref{eq:satellites} with $K = 8$. As in \cref{sec:results-long}, its propagation uses the Genz--Keister sparse grid of level $6$ described in \cref{sec:implementation}.
For the measurement, we consider a radar measurement at the surface point $(R_0, 0)$, that is at $(1, 0)$ in the dimensionless state. The radar measures the range in km and the bearing of the
re-entry vehicle,
\begin{equation}\label{eq:filter-radar}
y_k = \begin{bmatrix} R_0 \sqrt{(x_{1,t_k} - 1)^2 + x_{2,t_k}^2} \\
\mathrm{atan2}(x_{2,t_k},\, x_{1,t_k} - 1)
\end{bmatrix} + \zeta_k, \quad
\zeta_k \sim \mathcal{N}(0,\diag(\sigma_\rho^2,\sigma_\alpha^2)),
\end{equation}
$\sigma_\rho = 1$\,km, $\sigma_\alpha = 17$\,mrad, at $t_k = 16k$\,s for
$k = 1, \dots, 4$, so four measurements per realization.
Truth trajectories start from the prior mean with the true coefficient $x_5 = 0.6932$
\cite{julier2004,sarkka2007}. We run one hundred Monte Carlo realizations, each with its own truth trajectory, its own measurement sequence and its own bootstrap particle filter of $2^{20}$
particles as reference, propagated with the drag noise of \eqref{eq:reentry_sde} by the stochastic Heun scheme of \cref{sec:results-long} with a step of $5 \times 10^{-3}$\,s, four times that of \cref{sec:results-long}. 
We measure the performance of the filters by $\SW$ of \eqref{eq:sw1}.

For the Bayesian update, notice that Bayes' rule acts on the predicted mixture $p_\theta = \sum_i \lambda_i q_i$ componentwise \cite{alspach1972}. For component $i$, let
\begin{equation}\label{eq:sp-moments}
\hat y_i \coloneqq \Ex{q_i}[h(x)], \;\;
P^{yy}_i \coloneqq \mathrm{Cov}_{q_i}[h(x)] + \Sigma_\zeta, \;\;
P^{xy}_i \coloneqq \mathrm{Cov}_{q_i}[x, h(x)]
\end{equation}
be the predicted measurement, its covariance including the noise and the cross-covariance of state and measurement. For the projected filter, the three expectations under $q_i$ are evaluated on the nested Genz--Keister grid of \cref{sec:implementation} at level $4$, that is $481$ nodes exact to total degree nine, which is the degree of exactness of the tensor-product Gauss--Hermite
quadrature with $5^5 = 3\,125$ nodes. Let $\Gamma_i \coloneqq P^{xy}_i (P^{yy}_i)^{-1}$ be the gain. The updated component is given by \cite{alspach1972}
\begin{equation}\label{eq:gs-update}
\begin{aligned}
\mu_i^+ &= \mu_i + \Gamma_i (y - \hat{y}_i), \quad
\Sigma_i^+ = \Sigma_i - \Gamma_i P^{yy}_i \Gamma_i^\top,\\
\lambda_i^+ &\propto \lambda_i\, \mathcal{N}(y; \hat{y}_i, P^{yy}_i).
\end{aligned}
\end{equation}
The update \eqref{eq:gs-update} is used because it keeps the posterior in $\GM{n}$, so that the projected propagation of \cref{sec:fp} restarts from it.
For the nonlinear $h$ of \eqref{eq:filter-radar}, the moments are sigma-point sums, and the choice of quadrature rule affects the positive definiteness of the covariance matrices involved. A tensor-product Gauss--Hermite rule has positive weights, so that $P^{yy}_i$ is positive definite and $\Sigma_i^+$ positive semi-definite. On the other hand, the sparse-grid quadrature constructed from Genz--Keister univariate nodes carries negative weights, and hence offers no such positive-definiteness guarantee. We use the sparse-grid quadrature nonetheless, because positive definiteness was not violated in any of the runs reported below.

For the filtering benchmark, we use the predictors of \cref{sec:results-long}, each completed by a measurement update and started from the initial density it had there, SP--GSF \cite{emzir2026sip} from the nine-component split of $p_0$ and DS--KL, AGM--EKF and AMF from $p_0$. Three of them are updated by \eqref{eq:gs-update}, namely GM-$\Ltwo$, with the sigma-point moments \eqref{eq:sp-moments} on the Genz--Keister grid, and SP--GSF and DS--KL, on the tensor-product Gauss--Hermite rule. Since \cite{zanetti2025} treats the propagation only and leaves the measurement phase to existing schemes, the mixture of DS--KL is in addition reduced after every update to at most $32$ components by the bound of \cite{runnalls2007}, four times the number of components of the projected filter. AGM--EKF and AMF use the updates outlined in their references. In particular, AGM--EKF \cite{schneiderheinze2026} splits again before the update, with the same criterion evaluated on the measurement function $h$ and the tolerance $10^{-3}$, updates every component by the extended Kalman filter in Joseph form, applied in twenty partial updates with inflated measurement noise and relinearization at each of them, and reduces the mixture after every step by the bound of \cite{runnalls2007} to at most $100$ components and further while the smallest bound is below $0.01$. AMF \cite[Algorithm 4]{kim2026} updates every component by the square-root cubature update of \cite{kim2026}, weighting it by the cubature average of the likelihood.
In total, we have five Gaussian-mixture filtering methods. They share the dynamics, the measurements and the references. All are run in the continuous-discrete setting, with every component integrated adaptively and the diffusion included in the moment equations, the flow-map prediction or the projected flow.

\begin{figure}
\centering
\includegraphics[width=\columnwidth]{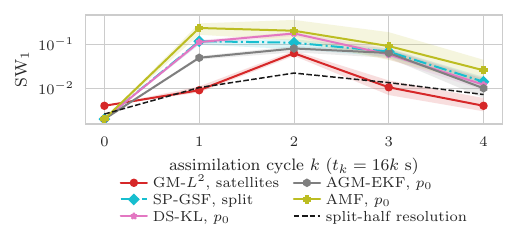}
\caption{Median $\SW$ to each realization's own particle-filter posterior over the one hundred realizations, with the interquartile band, against assimilation cycle; dashed, the median split-half resolution.}
\label{fig:filter-campaign}
\end{figure}

\Cref{tab:filter} and \cref{fig:filter-campaign} summarize the hundred realizations. 
The median $\SW$ of GM-$\Ltwo$ lies between $0.004$ and $0.062$ over the four updates, the largest value at the second update, and it is the smallest of the table at every update; at the first, third and fourth updates it lies at or below the split-half resolution, that is, within the sampling resolution of the reference. SP--GSF, started from the split, lies between $0.014$ and $0.116$. DS--KL does not improve uniformly on that fixed split, lying between $0.012$ and $0.174$ while growing to a median of $63$ components, and at most $73$, before the second update. AGM--EKF is the closest of the benchmark methods at the first, second and fourth updates, between $0.010$ and $0.080$ with between $4$ and $18$ components, and lies below the split SP--GSF at every update; at the third update DS--KL is slightly closer, $0.058$ against $0.063$. AMF lies between $0.026$ and $0.231$ with at most $63$ components. At the second update, cross-entropy orders the filters as $\SW$ does, the median gap to the projection being $0.24$ for AMF, $0.16$ for DS--KL, $0.08$ for SP--GSF and $0.05$ for AGM--EKF, and GM-$\Ltwo$ has the smallest median cross-entropy at every update. Every filter completes all one hundred realizations. 
Measured on one realization on an otherwise unloaded machine, after a compilation warm-up, the four cycles take $0.7$\,s for SP--GSF, $0.9$\,s for AMF, $6.6$\,s for AGM--EKF, $31$\,s for DS--KL, whose integration is restarted at every split, and $49$\,s for GM-$\Ltwo$, the medians of three runs on eight cores.
 \section{Conclusion}
\label{sec:conclusion}

We have developed the projection filter on the full Gaussian-mixture manifold. We show that when using the
direct $\Ltwo$ metric, the metric components can be calculated in closed form without involving quadrature. We evaluated the proposed projected Fokker--Planck equation and the resulting projection filter on simulations of the stochastic Lorenz system and of an atmospheric re-entry vehicle.
The results show that, with a fixed number of components, the proposed method delivers performance comparable to that of state-of-the-art adaptive-splitting methods. Its main limitation is that propagating the projected Fokker--Planck equation remains more expensive than the compared Gaussian-mixture methods, with the exception of DS--KL on the Lorenz system. This will be addressed in our next study.
 
\FloatBarrier   \section*{Declaration of generative AI and AI-assisted technologies in the manuscript preparation process}
During the preparation of this work the author used Claude Code for grammar, spelling and language editing. After
using this tool, the author reviewed and edited the content as needed and takes full responsibility for the content
of the published article.

\bibliographystyle{elsarticle-num}
\bibliography{ref}

\end{document}